\documentclass{article} 
\usepackage{iclr2026_conference,times}

\usepackage{amsmath,amssymb,amsthm,mathtools}
\usepackage{microtype}
\usepackage{graphicx}
\usepackage{booktabs}
\usepackage{array}
\usepackage{enumitem}
\usepackage{xcolor}
\usepackage{caption}
\usepackage{hyperref}
\usepackage{url}
\hypersetup{
    colorlinks=true,
    linkcolor=black,
    citecolor=black,
    urlcolor=black,
    pdfauthor={Keshav Acharya, Pitambar Acharya, Deepak Bastola},
    pdftitle={Random Perturbations of Data Graphs: A Spectral Approach to Robust Data Embedding}
}
\usepackage{cleveref}

\theoremstyle{plain}
\newtheorem{theorem}{Theorem}
\newtheorem{lemma}{Lemma}
\newtheorem{proposition}{Proposition}
\newtheorem{corollary}{Corollary}
\theoremstyle{definition}

\theoremstyle{remark}
\newtheorem{remark}{Remark}

\title{Random Perturbations of Data Graphs: A Spectral Approach to Robust Data Embedding}

\author{Keshav Acharya \\
Department of Mathematics \\
Embry Riddle Aeronautical University \\
Daytona Beach, FL, USA \\
\texttt{acharyak@erau.edu} \\
\And
Pitambar Acharya  \\
Department of Mathematics \\
University of Alabama at Birmingham \\
Birmingham, AL, USA \\
\texttt{pacharya@uab.edu} \\
\AND
Deepak Bastola \\
Department of Mathematics and Statistics \\
Florida Atlantic University \\
Boca Raton, FL, USA \\
\texttt{dbastola2022@fau.edu}
}

\iclrfinalcopy

\begin{document}

\maketitle
\thispagestyle{fancy}
\lhead{}
\rhead{}
\pagestyle{fancy}
\fancyhead{}
\renewcommand{\headrulewidth}{0pt}

\begin{abstract}
We study finite random Schr\"odinger operators obtained by adding an independent random diagonal potential to the combinatorial Laplacian of a weighted data graph. The resulting operator models node-level heterogeneity and provides a framework for analyzing the robustness of spectral embedding and clustering under random perturbations. We establish deterministic and high-probability bounds for the simultaneous displacement of the eigenvalues and show that, for Gaussian and more generally sub-Gaussian disorder, the perturbation scale is of order $\sigma\sqrt{\log n}$. Assuming that the Fiedler eigenvalue of the clean graph Laplacian is simple, we derive quantitative bounds for the corresponding perturbed eigendirection using its spectral separation. These estimates are combined with coordinate margins of the Fiedler vector to obtain high-probability bounds on clustering disagreement and a sufficient condition for exact preservation of the clean two-way spectral partition. Numerical experiments on a synthetic data graph and on Zachary's Karate Club network illustrate the theoretical estimates and examine eigenvalue displacement, eigenvector stability, clustering robustness, and finite-dimensional eigenvector concentration under increasing disorder.
\end{abstract}


\section{Introduction}
\label{sec:intro}

Spectral methods play a fundamental role in modern data science, machine learning, and network analysis. A common approach is to represent a dataset $\mathcal X=\{x_1,\ldots,x_n\}$ by a weighted similarity graph whose vertices correspond to observations and whose edge weights quantify pairwise similarity. Spectral clustering \citep{vonLuxburg2007,Ng2002,Rohe2011}, Laplacian eigenmaps \citep{Belkin2003}, and diffusion maps \citep{Coifman2006} are prominent examples of methods that exploit the eigenvalues and eigenvectors of graph-based operators to identify clusters, construct low-dimensional embeddings, and reveal geometric structure in high-dimensional data.

More precisely, let $G=(V,E,W)$ be a finite undirected weighted graph associated with the data, where $V=\{1,\ldots,n\}$ is the vertex set and $W=(w_{ij})_{i,j=1}^n$ is the weighted adjacency, or similarity, matrix. We assume
\[
w_{ij}=w_{ji}\geq 0,
\qquad
w_{ii}=0.
\]
The entry $w_{ij}$ measures the similarity between observations $x_i$ and $x_j$, with larger values corresponding to stronger similarity. The weighted degree of vertex $i$ is
\(
d_i=\sum_{j=1}^n w_{ij},
\)
and the associated degree matrix is $D=\operatorname{diag}(d_1,\ldots,d_n)$. The combinatorial weighted graph Laplacian is then $L=D-W$ \citep{Chung1997}. Since $W$ is symmetric and nonnegative, $L$ is a real symmetric positive semidefinite matrix satisfying
\[
L\mathbf 1=0.
\]
Its eigenvalues may therefore be ordered as
\[
0=\lambda_1\leq\lambda_2\leq\cdots\leq\lambda_n.
\]
When $G$ is connected, $\lambda_2>0$, and an eigenvector $u_2$ corresponding to $\lambda_2$ is called a Fiedler vector \citep{Fiedler1973}. The low-lying eigenvectors of $L$, and in particular $u_2$, provide important spectral coordinates for graph embedding and clustering. The effectiveness of such spectral methods depends on the stability of the relevant eigenvalues and eigenspaces. In applications, however, node-level heterogeneity: that is, variation among the local characteristics of individual vertices, may arise from measurement error, intrinsic variability, or other unobserved local effects. It is therefore natural to ask how strongly the spectral information encoded by $L$ changes under random vertex-wise perturbations. In particular, we seek conditions under which the eigenvalues and eigenvectors used for spectral embedding and clustering remain close to those of the unperturbed graph.

To model this random node-level heterogeneity, let $(\Omega,\mathcal F,\mathbb P)$ be a probability space, and let
\[
\xi_1,\ldots,\xi_n:\Omega\longrightarrow\mathbb R
\]
be independent real-valued random variables. In the baseline model, we assume
\[
\xi_i\overset{\mathrm{i.i.d.}}{\sim}\mathcal N(0,1),
\qquad i=1,\ldots,n,
\]
although the eigenvalue estimates developed below extend naturally to site variables satisfying a uniform sub-Gaussian tail bound \citep{Vershynin2018}. Define the random diagonal multiplication operator
\[
V_\omega
=
\operatorname{diag}\bigl(
\xi_1(\omega),\ldots,\xi_n(\omega)
\bigr)
\]
and consider the finite random Schr\"odinger operator
\begin{equation}
H_\omega=L+\sigma V_\omega,
\qquad \sigma\geq 0,
\label{eq:random-schrodinger}
\end{equation}
where $\xi_i(\omega)$ represents the random local variation at vertex $i$, and $\sigma$ controls the overall strength of the disorder.

The operator $H_\omega$ combines deterministic diffusion generated by the weighted graph with independent random on-site perturbations. It may be viewed as a finite-dimensional weighted-graph analogue of the Anderson model from mathematical physics \citep{Anderson1958,Pastur1992}. In the present data-analytic setting, however, the random potential is used primarily as a model of node-level heterogeneity and as a mechanism for studying the robustness of graph spectral information. The perturbation is diagonal and therefore does not directly represent random errors in the observed data points or edge weights, which would generally produce dependent and nondiagonal perturbations of the graph Laplacian.

It is important to emphasize that $H_\omega$ is generally not itself a graph Laplacian. Indeed,
\[
H_\omega\mathbf 1
=
\sigma V_\omega\mathbf 1
\neq0
\]
almost surely under the Gaussian model when $\sigma>0$, and $H_\omega$ need not be positive semidefinite. Thus, the second ordered eigenvector of $H_\omega$ does not automatically possess the variational or graph-cut interpretation of a Fiedler vector. Instead, our objective is to identify a perturbative regime in which the eigenvectors of $H_\omega$ remain sufficiently close to the corresponding eigenvectors of $L$ that they continue to provide useful approximations to the clean spectral embedding.

The spectral theory of random Schr\"odinger operators has been developed extensively in mathematical physics; see, for example, \citet{Aizenman1993}, \citet{Pastur1992}, and \citet{Stolz2011}. In infinite-volume settings, Anderson localization is commonly associated with pure point spectrum and spatially localized eigenfunctions, and rigorous localization results are known for broad classes of random operators \citep{FroehlichSpencer1983,Aizenman1993}. Random Schr\"odinger operators have also been investigated on non-Euclidean and random graph structures, including tree-like and sparse random graphs \citep{Aizenman2006,Bordenave2010}. These theories motivate the study of random diagonal disorder on data graphs, although they do not by themselves imply localization for the finite and irregular weighted graphs considered here. In parallel, graph-based data analysis has led to extensive work on the spectral properties of graph Laplacians and the stability of their eigenvectors. Under suitable sampling, bandwidth, and regularity assumptions, graph Laplacians constructed from point-cloud data can approximate continuum differential operators. Related consistency and stability questions arise in spectral clustering and manifold learning; see, for example, \citet{Belkin2003}, \citet{vonLuxburg2007}, and \citet{vonLuxburg2008}. A fundamental tool for analyzing the perturbation of eigenspaces is the Davis--Kahan $\sin\Theta$ theorem \citep{DavisKahan1970}, together with its modern variants and statistically oriented formulations \citep{Vu2011,Yu2015,Rohe2011}.

The purpose of this paper is to connect these two viewpoints by studying random Schr\"odinger perturbations of graph Laplacians from the perspective of spectral embedding and clustering stability. This provides a finite-dimensional framework in which probabilistic control of the random potential can be translated into quantitative guarantees for the robustness of graph-based spectral methods.

\subsection{Contributions}

The main contributions of the paper are as follows.

\begin{enumerate}[label=(\roman*)]
\item We derive deterministic simultaneous bounds for the displacement of all ordered eigenvalues of $H_\omega$ (\Cref{thm:det}) and combine them with concentration estimates for the random diagonal potential \citep{Tropp2015}. In the Gaussian case, this yields a high-probability perturbation scale of order $\sigma\sqrt{\log n}$ (\Cref{thm:prob}). The same argument extends to independent site variables satisfying a uniform sub-Gaussian tail bound (\Cref{lem:subgaussian}).

\item Assuming that the Fiedler eigenvalue $\lambda_2$ of the clean graph Laplacian is simple, we obtain an explicit perturbation estimate for its corresponding eigendirection (\Cref{prop:fiedler}). The relevant spectral separation is $\delta_2=\min\{\lambda_2,\lambda_3-\lambda_2\}$, which measures the isolation of the Fiedler eigenvalue from both the constant mode and the next higher Laplacian mode.

\item We translate eigendirection stability into a vertex-level stability result for two-way spectral clustering (\Cref{thm:cluster}). By combining the eigenvector perturbation estimate with the coordinate margins $|u_2(i)|$, $i=1,\ldots,n$, we obtain high-probability bounds on the disagreement between the clean and perturbed sign partitions, and an explicit sufficient threshold on the disorder strength under which the entire clean partition is preserved with prescribed probability (\Cref{cor:exact-clean}).

\item We complement the theoretical analysis with reproducible numerical experiments on a synthetic point-cloud graph and on Zachary's Karate Club network \citep{Zachary1977}, examining eigenvalue displacement, eigenvector deviation, clustering disagreement, and finite-dimensional eigenvector concentration as the disorder strength increases.
\end{enumerate}

The remainder of the paper is organized as follows. \Cref{sec:prelim} introduces the necessary spectral graph and matrix perturbation preliminaries. \Cref{sec:spectral} develops deterministic and probabilistic eigenvalue perturbation estimates. \Cref{sec:clustering} studies stability of the Fiedler eigendirection and the resulting two-way spectral partition. \Cref{sec:experiments} presents the numerical experiments. \Cref{sec:discussion,sec:conclusion} discuss the scope and limitations of the model and summarize the main conclusions.

\section{Model and preliminaries}
\label{sec:prelim}

In this section, we introduce the spectral and probabilistic tools used throughout the paper. We first recall the basic properties of the weighted graph Laplacian and then formulate the random diagonal perturbation model. We also record the matrix perturbation and concentration estimates needed to control the eigenvalues and eigenvectors of the operator $H_\omega$. These preliminary results provide the foundation for the spectral stability and clustering estimates developed in the subsequent sections.

\begin{lemma}
\label{lem:weighted-laplacian}
Let $L$ be the weighted graph Laplacian introduced above. Then $L$ is real symmetric and positive semidefinite, and its eigenvalues may be ordered as
\[
0=\lambda_1\leq\lambda_2\leq\cdots\leq\lambda_n.
\]
Moreover, $L$ admits an orthonormal eigenbasis $u_1,\ldots,u_n$ of $\mathbb R^n$, where $u_1=\mathbf 1/\sqrt n$. The multiplicity of the eigenvalue $0$ equals the number of connected components of $G$. In particular,
\[
\lambda_2>0
\quad\Longleftrightarrow\quad
G \text{ is connected.}
\]
If $G$ is connected, then $\lambda_2$ is the algebraic connectivity (or Fiedler value) of $G$, and any corresponding normalized eigenvector $u_2$ is called a Fiedler vector.
\end{lemma}

\begin{proof}
Since $D$ is diagonal and $W=W^\top$, the matrix $L=D-W$ is real symmetric. For every $x\in\mathbb R^n$,
\begin{align*}
x^\top Lx
 =
\sum_{i=1}^n d_i x_i^2
-
\sum_{i,j=1}^n w_{ij}x_i x_j
  =
\frac12\sum_{i,j=1}^n
w_{ij}(x_i-x_j)^2
\ge0.
\end{align*}
Thus $L$ is positive semidefinite. Furthermore, for every $i$,
\[
(L\mathbf1)_i
=
d_i-\sum_{j=1}^n w_{ij}
=
0.
\]
Hence $L\mathbf1=0$, so $0$ is an eigenvalue of $L$ with normalized eigenvector $\mathbf1/\sqrt n$. Since $L$ is real symmetric and positive semidefinite, the spectral theorem yields an orthonormal eigenbasis with nonnegative real eigenvalues, which may be ordered as
\[
0=\lambda_1(L)\le\lambda_2(L)\le\cdots\le\lambda_n(L).
\]
Finally, the nullity of $L$ equals the number of connected components of $G$. Indeed, a vector belongs to $\ker L$ if and only if it is constant on every connected component. Therefore, $0$ is a simple eigenvalue if and only if $G$ is connected, which is equivalent to $\lambda_2(L)>0$.
\end{proof}

Since $G$ has $n$ vertices, $H_\omega$ is an $n\times n$ matrix. Moreover, for every fixed $\omega\in\Omega$, the matrix $H_\omega$ is real symmetric. The finite-dimensional spectral theorem therefore implies that its spectrum is discrete and consists of exactly $n$ real eigenvalues, counted with multiplicity, and that it admits an orthonormal basis of real-valued eigenvectors. We denote its ordered eigenvalues by
\[
\widetilde\lambda_1(\omega)
\leq
\widetilde\lambda_2(\omega)
\leq\cdots\leq
\widetilde\lambda_n(\omega),
\]
and choose an associated orthonormal eigenbasis $\widetilde u_1(\omega),\ldots,\widetilde u_n(\omega)$. When an eigenvalue has multiplicity greater than one, its individual eigenvectors are not uniquely determined; in that case, the corresponding invariant subspace is the natural object to consider.

\subsection{Spectral embedding and clustering}
\label{subsec:embedding}

The eigenvectors associated with the smallest eigenvalues of the graph Laplacian provide low-dimensional representations of the vertices that reflect the connectivity structure of the graph. These spectral coordinates form the basis of spectral embedding and can subsequently be used to partition the vertices into clusters. We briefly recall this construction, with particular emphasis on the Fiedler vector; the two-way spectral partition is the main object considered in this work.

Let $q\ge2$ denote the desired number of clusters. We define the nonconstant Laplacian embedding matrix by
\[
U_{q-1}
=
\bigl[u_2,\ldots,u_q\bigr]
\in\mathbb R^{n\times(q-1)}.
\]
The $i$-th row of $U_{q-1}$ defines the spectral coordinate
\[
\Phi:V\longrightarrow\mathbb R^{q-1},
\qquad
\Phi(i)
=
\bigl(u_2(i),\ldots,u_q(i)\bigr).
\]
A partition of $V$ is obtained by applying the $k$-means algorithm with $k=q$ to the spectral coordinates $\{\Phi(i):i\in V\}$. Specifically, the algorithm seeks to minimize the within-cluster sum of squares
\[
\min_{\mathcal C}
\sum_{r=1}^{q}
\sum_{i\in C_r}
\|\Phi(i)-\mu_r\|_2^2,
\qquad
\mu_r=\frac{1}{|C_r|}
\sum_{i\in C_r}\Phi(i),
\]
where $\mu_r$ is the centroid of the $r$-th cluster. The minimization is taken over all partitions of $V$ into $q$ nonempty clusters. The resulting partition groups vertices with similar spectral coordinates, thereby capturing the underlying connectivity structure of the graph:
\[
\mathcal C
=
\{C_1,\ldots,C_q\},
\qquad
V=\bigcup_{r=1}^q C_r,
\qquad
C_r\cap C_s=\varnothing
\quad (r\ne s).
\]
For comparison, define
\[
\widetilde U_{q-1}
=
\bigl[\widetilde u_2,\ldots,\widetilde u_q\bigr]
\in\mathbb R^{n\times(q-1)}
\]
and the associated random coordinates
\[
\widetilde\Phi_\omega(i)
=
\bigl(\widetilde u_2(i),\ldots,\widetilde u_q(i)\bigr)
\in\mathbb R^{q-1}.
\]
Applying $q$-means to $\{\widetilde\Phi_\omega(i):i\in V\}$ produces a random partition $\widetilde{\mathcal C}_\omega$. Because $H_\omega$ is not itself a graph Laplacian, $\widetilde U_{q-1}$ does not automatically possess the usual graph-cut interpretation of a Laplacian spectral embedding. Its use as an approximate spectral embedding must therefore be justified by showing that its column space remains close to that of $U_{q-1}$. Such a comparison requires a spectral-separation assumption and will be obtained below using the Davis--Kahan theorem.

To motivate the clean embedding, suppose that $G$ has exactly $q$ connected components. Then
\[
\lambda_1(L)=\cdots=\lambda_q(L)=0,
\qquad
\lambda_{q+1}(L)>0,
\]
and the nullspace of $L$ is spanned by the indicator vectors of the connected components. An orthonormal basis of this nullspace may be chosen as the normalized component-indicator vectors. After removing the constant direction $\mathbf1/\sqrt n$, the remaining $(q-1)$-dimensional subspace contains the information needed to distinguish the $q$ components. For graphs with approximately separated communities, the corresponding low-dimensional eigenspace provides a continuous relaxation of this ideal construction.

In the special case $q=2$, the nonconstant embedding is one-dimensional:
\[
\Phi(i)=u_2(i),
\]
where $u_2$ is a Fiedler vector of $L$. A bipartition may be obtained by thresholding at zero:
\[
C_1=\{i\in V:u_2(i)\ge0\},
\qquad
C_2=\{i\in V:u_2(i)<0\}.
\]
After choosing the sign of $\widetilde u_2$ so that $\langle \widetilde u_2,u_2\rangle\ge0$, the second ordered eigenvector of $H_\omega$ defines the comparison partition
\[
\widetilde C_1(\omega)
=
\{i\in V:\widetilde u_2(i)\ge0\},
\qquad
\widetilde C_2(\omega)
=
\{i\in V:\widetilde u_2(i)<0\}.
\]
Agreement between these two partitions, up to an interchange of the cluster labels, measures the stability of the clean Fiedler bipartition under the random diagonal perturbation.

\begin{lemma}
\label{lem:subgaussian}
Suppose the site variables satisfy the uniform sub-Gaussian tail bound
\[
\mathbb P(|\xi_i|>t)
\le
2\exp\!\left(-\frac{t^2}{K^2}\right),
\qquad
t\ge0,\quad i=1,\ldots,n,
\]
for some $K>0$. Then, for every $\alpha\in(0,1)$,
\[
\mathbb P\left(
\|V_\omega\|_{\mathrm{op}}
\le
K\sqrt{\log\!\left(\frac{2n}{\alpha}\right)}
\right)
\ge 1-\alpha.
\]
Consequently, with probability at least $1-\alpha$,
\[
\max_{1\le k\le n}
|\widetilde\lambda_k-\lambda_k|
\le
\sigma K
\sqrt{\log\!\left(\frac{2n}{\alpha}\right)}.
\]
\end{lemma}

\begin{proof}
Since $V_\omega$ is diagonal, $\|V_\omega\|_{\mathrm{op}}=\max_{1\le i\le n}|\xi_i|$. For every $t\ge0$, the union bound gives
\begin{align*}
\mathbb P\left(
\|V_\omega\|_{\mathrm{op}}>t
\right)
  =
\mathbb P\left(
\bigcup_{i=1}^n\{|\xi_i|>t\}
\right) \le
\sum_{i=1}^n\mathbb P(|\xi_i|>t) \le
2n\exp\!\left(-\frac{t^2}{K^2}\right).
\end{align*}
Choose $t_\alpha=K\sqrt{\log\!\left(\frac{2n}{\alpha}\right)}$. Then
\[
2n\exp\!\left(-\frac{t_\alpha^2}{K^2}\right)
=
2n\exp\!\left(
-\log\!\left(\frac{2n}{\alpha}\right)
\right)
=
\alpha.
\]
Therefore, $\mathbb P\left(\|V_\omega\|_{\mathrm{op}}\le t_\alpha\right)\ge1-\alpha$. For every realization $\omega$, Weyl's inequality \citep{Weyl1912,HornJohnson2013} yields
\[
\left|
\lambda_k(H_\omega)-\lambda_k(L)
\right|
\le
\|H_\omega-L\|_{\mathrm{op}}
=
\sigma\|V_\omega\|_{\mathrm{op}}
\]
for every $k=1,\ldots,n$. Hence, on the preceding event,
\[
\max_{1\le k\le n}
\left|
\lambda_k(H_\omega)-\lambda_k(L)
\right|
\le
\sigma K
\sqrt{\log\!\left(\frac{2n}{\alpha}\right)}.
\]
This proves the result.
\end{proof}

\section{Eigenvalue and eigenvector perturbation bounds}
\label{sec:spectral}

We now study how the random diagonal perturbation $H_\omega$ affects the spectral structure of the clean graph Laplacian $L$. We first control the displacement of the ordered eigenvalues in terms of the operator norm of the perturbation and then combine this estimate with probabilistic bounds on $V_\omega$. We next turn to eigenvector stability, with particular emphasis on the Fiedler eigendirection. These estimates quantify the dependence of spectral stability on the disorder strength and the relevant spectral separation, and provide the basis for the clustering-stability results developed in the next section. Throughout this section, we write
\[
\lambda_k=\lambda_k(L),
\qquad
\widetilde\lambda_k(\omega)=\lambda_k(H_\omega),
\qquad
k=1,\ldots,n,
\]
where the eigenvalues are arranged in nondecreasing order. We suppress the dependence on $\omega$ when no confusion can arise. We use $\|\cdot\|_{\mathrm{op}}$ for the Euclidean operator norm. The following result is an immediate consequence of Weyl's inequality for self-adjoint matrices \citep{Weyl1912}.

\begin{theorem}[Deterministic eigenvalue perturbation bound]
\label{thm:det}
For every realization $\omega\in\Omega$,
\[
\max_{1\le k\le n}
\left|
\widetilde\lambda_k(\omega)-\lambda_k
\right|
\le
\sigma\|V_\omega\|_{\mathrm{op}}
=
\sigma\max_{1\le i\le n}|\xi_i(\omega)|.
\]
\end{theorem}

\begin{proof}
For every fixed $\omega$, define $E_\omega:=H_\omega-L=\sigma V_\omega$. Since $V_\omega$ is diagonal,
\[
\|E_\omega\|_{\mathrm{op}}
=
\sigma\|V_\omega\|_{\mathrm{op}}
=
\sigma\max_{1\le i\le n}|\xi_i(\omega)|.
\]
Weyl's inequality gives
\[
\left|
\lambda_k(L+E_\omega)-\lambda_k(L)
\right|
\le
\|E_\omega\|_{\mathrm{op}},
\qquad
k=1,\ldots,n.
\]
Since $L+E_\omega=H_\omega$, the result follows simultaneously for all $k$.
\end{proof}

We next specialize to independent standard Gaussian site variables.

\begin{theorem}
\label{thm:prob}
Suppose that $\xi_i\overset{\mathrm{i.i.d.}}{\sim}\mathcal N(0,1)$, $i=1,\ldots,n$. Then, for every $\alpha\in(0,1)$, with probability at least $1-\alpha$,
\begin{equation}
\label{eq:prob-general}
\max_{1\le k\le n}
\left|
\widetilde\lambda_k-\lambda_k
\right|
\le
\sigma
\sqrt{
2\log\!\left(\frac{2n}{\alpha}\right)
}.
\end{equation}
In particular, with probability at least $1-2/n$,
\begin{equation}
\label{eq:probbound}
\max_{1\le k\le n}
\left|
\widetilde\lambda_k-\lambda_k
\right|
\le
2\sigma\sqrt{\log n}.
\end{equation}
\end{theorem}

\begin{proof}
For a standard Gaussian random variable $\xi_i$,
\[
\mathbb P(|\xi_i|>t)
\le
2e^{-t^2/2},
\qquad t\ge0.
\]
Therefore, by the union bound,
\begin{align*}
\mathbb P\left(
\max_{1\le i\le n}|\xi_i|>t
\right)
 \le
\sum_{i=1}^n
\mathbb P(|\xi_i|>t) \le
2n e^{-t^2/2}.
\end{align*}
Choose $t_\alpha=\sqrt{2\log\!\left(\frac{2n}{\alpha}\right)}$. Then
\[
2n e^{-t_\alpha^2/2}
=
2n\exp\left(
-\log\!\left(\frac{2n}{\alpha}\right)
\right)
=
\alpha.
\]
Thus, $\mathbb P\left(\max_{1\le i\le n}|\xi_i|\le t_\alpha\right)\ge 1-\alpha$. Combining this estimate with \Cref{thm:det} proves \eqref{eq:prob-general}. Taking $\alpha=2/n$ gives
\[
t_\alpha
=
\sqrt{
2\log\!\left(\frac{2n}{2/n}\right)
}
=
\sqrt{4\log n}
=
2\sqrt{\log n},
\]
which proves \eqref{eq:probbound}.
\end{proof}

\begin{remark}[Order of the Gaussian bound]
\label{rem:gaussian-order}
For independent standard Gaussian variables,
\[
\mathbb E\left[
\max_{1\le i\le n}|\xi_i|
\right]
=
\Theta(\sqrt{\log n}).
\]
Thus, the dependence on $n$ in \Cref{thm:prob} is optimal up to numerical constants. The theorem does not claim that the particular constant in \eqref{eq:probbound} is optimal.
\end{remark}

We now consider perturbations of an isolated eigenvector. The following form is a standard consequence of the Davis--Kahan $\sin\Theta$ theorem \citep{DavisKahan1970,Yu2015}.

\begin{theorem}[Perturbation of a simple eigenvector]
\label{thm:dk-simple}
Let $A$ and $\widetilde A=A+E$ be real symmetric matrices. Suppose that $\lambda_j(A)$ is simple, and define its spectral separation by
\[
\delta_j
:=
\min_{\ell\ne j}
|\lambda_j(A)-\lambda_\ell(A)|
>0.
\]
Let $u_j$ be a normalized eigenvector of $A$ corresponding to $\lambda_j(A)$, and let $\widetilde u_j$ be a normalized eigenvector of $\widetilde A$ corresponding to its $j$-th ordered eigenvalue. If $\|E\|_{\mathrm{op}}<\delta_j$, then the sign of $\widetilde u_j$ may be chosen so that $\langle \widetilde u_j,u_j\rangle\ge0$, and
\begin{equation}
\label{eq:dk-simple}
\|\widetilde u_j-u_j\|_2
\le
\frac{
\sqrt{2}\,\|E\|_{\mathrm{op}}
}{
\delta_j-\|E\|_{\mathrm{op}}
}.
\end{equation}
In particular, if $\|E\|_{\mathrm{op}}\le\frac{\delta_j}{2}$, then
\begin{equation}
\label{eq:dk-simple-half}
\|\widetilde u_j-u_j\|_2
\le
\frac{2\sqrt{2}\,\|E\|_{\mathrm{op}}}{\delta_j}.
\end{equation}
\end{theorem}

\begin{proof}
Write $\lambda=\lambda_j(A)$, $\widetilde\lambda=\lambda_j(\widetilde A)$, $u=u_j$, $\widetilde u=\widetilde u_j$. By Weyl's inequality,
\[
|\widetilde\lambda-\lambda|
\le
\|E\|_{\mathrm{op}}.
\]
Let $P=uu^\top$, $P^\perp=I-P$. Since $(A+E)\widetilde u=\widetilde\lambda\widetilde u$, we have $(A-\widetilde\lambda I)\widetilde u=-E\widetilde u$. Applying $P^\perp$ and using the fact that $P^\perp$ commutes with $A$, we obtain
\[
(A-\widetilde\lambda I)P^\perp\widetilde u
=
-P^\perp E\widetilde u.
\]
The spectrum of $A$ restricted to $u^\perp$ consists of the eigenvalues $\lambda_\ell(A)$ with $\ell\ne j$. For every such $\ell$,
\begin{align*}
|\lambda_\ell(A)-\widetilde\lambda|
\ge
|\lambda_\ell(A)-\lambda|
-
|\widetilde\lambda-\lambda|\ge
\delta_j-\|E\|_{\mathrm{op}}.
\end{align*}
Therefore,
\[
\|P^\perp\widetilde u\|_2
\le
\frac{
\|E\|_{\mathrm{op}}
}{
\delta_j-\|E\|_{\mathrm{op}}
}.
\]
If $\theta\in[0,\pi/2]$ denotes the acute angle between the one-dimensional subspaces spanned by $u$ and $\widetilde u$, then $\sin\theta=\|P^\perp\widetilde u\|_2$. Choosing the sign of $\widetilde u$ so that $\langle\widetilde u,u\rangle\ge0$ gives
\[
\|\widetilde u-u\|_2
=
2\sin\left(\frac{\theta}{2}\right)
\le
\sqrt{2}\sin\theta.
\]
Combining the preceding estimates gives \eqref{eq:dk-simple}. If $\|E\|_{\mathrm{op}}\le\delta_j/2$, then $\delta_j-\|E\|_{\mathrm{op}}\ge\delta_j/2$, and \eqref{eq:dk-simple-half} follows.
\end{proof}

We now apply \Cref{thm:dk-simple} to the Fiedler vector of the clean graph Laplacian. Recall that the corresponding eigenvector of $H_\omega$ is not itself a Fiedler vector because $H_\omega$ is not a graph Laplacian.

\begin{proposition}[Deviation from the clean Fiedler vector]
\label{prop:fiedler}
Assume that $n\ge3$, that $G$ is connected, and that $\lambda_2(L)$ is simple. Define
\[
\delta_2
:=
\min\{
\lambda_2-\lambda_1,\,
\lambda_3-\lambda_2
\}
=
\min\{
\lambda_2,\,
\lambda_3-\lambda_2
\}
>0.
\]
Let $u_2$ be a normalized Fiedler vector of $L$, and let $\widetilde u_2$ be a normalized eigenvector of $H_\omega$ corresponding to its second ordered eigenvalue. Choose its sign so that $\langle\widetilde u_2,u_2\rangle\ge0$. For $\alpha\in(0,1)$, define
\[
\varepsilon_\alpha
:=
\sigma
\sqrt{
2\log\!\left(\frac{2n}{\alpha}\right)
}.
\]
If $\varepsilon_\alpha<\delta_2$, then, with probability at least $1-\alpha$,
\begin{equation}
\label{eq:fiedler-general}
\|\widetilde u_2-u_2\|_2
\le
\frac{
\sqrt{2}\,\varepsilon_\alpha
}{
\delta_2-\varepsilon_\alpha
}.
\end{equation}
If, more specifically, $\varepsilon_\alpha\le\delta_2/2$, then, with probability at least $1-\alpha$,
\begin{equation}
\label{eq:fiedler}
\|\widetilde u_2-u_2\|_2
\le
\frac{
2\sqrt{2}\,\varepsilon_\alpha
}{
\delta_2
}.
\end{equation}
\end{proposition}

\begin{proof}
By \Cref{thm:prob}, with probability at least $1-\alpha$,
\[
\|H_\omega-L\|_{\mathrm{op}}
=
\sigma\|V_\omega\|_{\mathrm{op}}
\le
\varepsilon_\alpha.
\]
On this event, apply \Cref{thm:dk-simple} with $A=L$, $\widetilde A=H_\omega$, $E=\sigma V_\omega$, $j=2$. The spectral separation of the simple eigenvalue $\lambda_2(L)$ is
\[
\delta_2
=
\min\{\lambda_2-\lambda_1,\lambda_3-\lambda_2\}.
\]
Therefore, if $\varepsilon_\alpha<\delta_2$, \Cref{thm:dk-simple} gives \eqref{eq:fiedler-general}. If $\varepsilon_\alpha\le\delta_2/2$, the simplified estimate \eqref{eq:fiedler} follows from \eqref{eq:dk-simple-half}.
\end{proof}

\begin{corollary}[A bound with probability $1-2/n$]
\label{cor:fiedler-n}
Under the assumptions of \Cref{prop:fiedler}, suppose that
\[
2\sigma\sqrt{\log n}
\le
\frac{\delta_2}{2}.
\]
Then, with probability at least $1-2/n$,
\[
\|\widetilde u_2-u_2\|_2
\le
\frac{
4\sqrt{2}\,\sigma\sqrt{\log n}
}{
\delta_2
}.
\]
\end{corollary}

\begin{proof}
Set $\alpha=2/n$ in \Cref{prop:fiedler}. Then
\[
\varepsilon_\alpha
=
\sigma
\sqrt{
2\log\!\left(\frac{2n}{2/n}\right)
}
=
2\sigma\sqrt{\log n}.
\]
The conclusion follows from \eqref{eq:fiedler}.
\end{proof}

\section{Clustering stability}
\label{sec:clustering}

This section translates the eigenvector perturbation estimates from the preceding section into stability guarantees for spectral clustering. Since a two-way spectral partition is determined by the signs of the coordinates of the Fiedler vector, preservation of the clean clustering depends not only on the spectral separation of $\lambda_2(L)$, but also on how far the coordinates of $u_2$ lie from zero. We first quantify the number of vertices whose labels may change under diagonal disorder and then derive sufficient conditions for exact recovery of the clean sign partition with high probability. Because the perturbed operator $H_\omega$ is generally not a graph Laplacian, the resulting partition is interpreted as a comparison partition induced by its second eigenvector. Throughout this section, assume that the hypotheses of \Cref{prop:fiedler} hold. Thus, $G$ is connected, $\lambda_2(L)$ is simple, and
\[
\delta_2
=
\min\{\lambda_2,\lambda_3-\lambda_2\}
>0.
\]
Let $u_2$ be a normalized Fiedler vector of $L$, and let $\widetilde u_2$ be a normalized eigenvector of $H_\omega$ corresponding to its second ordered eigenvalue. We choose the sign of $\widetilde u_2$ so that $\langle\widetilde u_2,u_2\rangle\ge0$. Define the clean sign partition by
\[
C_+
=
\{i\in V:u_2(i)\ge0\},
\qquad
C_-
=
\{i\in V:u_2(i)<0\},
\]
and define the perturbed comparison partition by
\[
\widetilde C_+(\omega)
=
\{i\in V:\widetilde u_2(i)\ge0\},
\qquad
\widetilde C_-(\omega)
=
\{i\in V:\widetilde u_2(i)<0\}.
\]
Because $H_\omega$ is not a graph Laplacian, we refer to this as a comparison partition rather than the Fiedler partition of $H_\omega$. For $\alpha\in(0,1)$, define
\[
\varepsilon_\alpha
=
\sigma
\sqrt{
2\log\!\left(\frac{2n}{\alpha}\right)
}
\]
and, whenever $\varepsilon_\alpha<\delta_2$, define
\begin{equation}
\label{eq:Balpha}
B_\alpha
:=
\frac{
\sqrt{2}\,\varepsilon_\alpha
}{
\delta_2-\varepsilon_\alpha
}.
\end{equation}

\begin{theorem}[Nodewise stability of the sign partition]
\label{thm:cluster}
Suppose that $\varepsilon_\alpha<\delta_2$. Then, with probability at least $1-\alpha$,
\begin{equation}
\label{eq:cluster-vector-bound}
\|\widetilde u_2-u_2\|_2
\le B_\alpha.
\end{equation}
On the same event, every vertex $i$ satisfying
\begin{equation}
\label{eq:node-margin}
|u_2(i)|>B_\alpha
\end{equation}
is assigned to the same side of the clean and perturbed sign partitions. Equivalently, $\operatorname{sign}(\widetilde u_2(i))=\operatorname{sign}(u_2(i))$ for every vertex satisfying \eqref{eq:node-margin}.
\end{theorem}

\begin{proof}
By \Cref{prop:fiedler}, the event $\mathcal A_\alpha=\left\{\|\widetilde u_2-u_2\|_2\le B_\alpha\right\}$ has probability at least $1-\alpha$. Fix $\omega\in\mathcal A_\alpha$ and a vertex $i$ such that $|u_2(i)|>B_\alpha$. Since
\[
|\widetilde u_2(i)-u_2(i)|
\le
\|\widetilde u_2-u_2\|_\infty
\le
\|\widetilde u_2-u_2\|_2
\le
B_\alpha,
\]
we have $|\widetilde u_2(i)-u_2(i)|<|u_2(i)|$. If $u_2(i)>0$, then $\widetilde u_2(i)\ge u_2(i)-|\widetilde u_2(i)-u_2(i)|>0$. If $u_2(i)<0$, then $\widetilde u_2(i)\le u_2(i)+|\widetilde u_2(i)-u_2(i)|<0$. Thus $\widetilde u_2(i)$ and $u_2(i)$ have the same sign.
\end{proof}

\begin{remark}[Role of the coordinate margin]
\label{rem:coordinate-margin}
An $\ell^2$ eigenvector perturbation bound does not by itself guarantee that every vertex retains its cluster assignment. Stability of the sign partition also depends on the coordinate margins $|u_2(i)|$. Vertices for which $u_2(i)$ is close to zero may change sides under an arbitrarily small perturbation.
\end{remark}

Define the minimum coordinate margin of the clean Fiedler vector by
\[
m_2
:=
\min_{1\le i\le n}|u_2(i)|.
\]

\begin{corollary}[Exact preservation of the clean partition]
\label{cor:exact-clean}
Suppose that $m_2>0$ and
\begin{equation}
\label{eq:exact-condition}
\varepsilon_\alpha
<
\frac{m_2\delta_2}{\sqrt{2}+m_2}.
\end{equation}
Then, with probability at least $1-\alpha$, $\widetilde C_+(\omega)=C_+$ and $\widetilde C_-(\omega)=C_-$.
\end{corollary}

\begin{proof}
Condition \eqref{eq:exact-condition} implies $\varepsilon_\alpha<\delta_2$ and
\begin{align*}
B_\alpha<m_2
&\iff
\frac{\sqrt{2}\,\varepsilon_\alpha}
{\delta_2-\varepsilon_\alpha}
<m_2
\iff
(\sqrt{2}+m_2)\varepsilon_\alpha
<m_2\delta_2.
\end{align*}
Consequently, $|u_2(i)|\ge m_2>B_\alpha$ for every $i\in V$. The conclusion now follows from \Cref{thm:cluster}.
\end{proof}

\begin{remark}[A sufficient disorder threshold]
\label{rem:threshold}
Condition \eqref{eq:exact-condition} may equivalently be written as
\[
\sigma
<
\sigma_\alpha^*
:=
\frac{
m_2\delta_2
}{
(\sqrt{2}+m_2)
\sqrt{
2\log\!\left(\dfrac{2n}{\alpha}\right)
}
}.
\]
This is a sufficient condition for exact preservation of the clean sign partition, not a sharp phase-transition threshold. If $m_2=0$, no positive threshold of this form can guarantee preservation of every vertex.
\end{remark}

Define the clean and perturbed sign labels by
\[
s_i
=
\begin{cases}
 1, & u_2(i)\ge0,\\
-1, & u_2(i)<0,
\end{cases}
\qquad
\widetilde s_i(\omega)
=
\begin{cases}
 1, & \widetilde u_2(i)\ge0,\\
-1, & \widetilde u_2(i)<0.
\end{cases}
\]
The disagreement rate between the perturbed and clean partitions is
\[
\operatorname{err}_{\mathrm{clean}}(\omega)
=
\frac1n
\#\left\{
i\in V:
\widetilde s_i(\omega)\ne s_i
\right\}.
\]

\begin{corollary}[Disagreement bound]
\label{cor:miscluster}
Suppose that $\varepsilon_\alpha<\delta_2$. Then, with probability at least $1-\alpha$,
\begin{equation}
\label{eq:miscluster-high-prob}
\operatorname{err}_{\mathrm{clean}}(\omega)
\le
\frac1n
\#\left\{
i\in V:
|u_2(i)|\le B_\alpha
\right\}.
\end{equation}
Moreover,
\begin{equation}
\label{eq:miscluster-expectation}
\mathbb E_\omega[
\operatorname{err}_{\mathrm{clean}}
]
\le
\alpha
+
\frac1n
\#\left\{
i\in V:
|u_2(i)|\le B_\alpha
\right\}.
\end{equation}
\end{corollary}

\begin{proof}
On the event $\mathcal A_\alpha$ from the proof of \Cref{thm:cluster}, a vertex can change its sign assignment only if $|u_2(i)|\le B_\alpha$. This proves \eqref{eq:miscluster-high-prob}. For the expectation bound, decompose
\[
\mathbb E_\omega[\operatorname{err}_{\mathrm{clean}}]
=
\mathbb E_\omega[\operatorname{err}_{\mathrm{clean}}\mathbf1_{\mathcal A_\alpha}]
+
\mathbb E_\omega[\operatorname{err}_{\mathrm{clean}}\mathbf1_{\mathcal A_\alpha^c}].
\]
On $\mathcal A_\alpha$, inequality \eqref{eq:miscluster-high-prob} holds. On $\mathcal A_\alpha^c$, we use the trivial bound $0\le\operatorname{err}_{\mathrm{clean}}\le1$. Since $\mathbb P(\mathcal A_\alpha^c)\le\alpha$, we obtain \eqref{eq:miscluster-expectation}.
\end{proof}

Suppose now that an external ground-truth bipartition is available, with labels $y_i\in\{-1,1\}$, $i=1,\ldots,n$. Because cluster labels are defined only up to a global sign, define
\[
\operatorname{err}(a,y)
:=
\min_{\tau\in\{-1,1\}}
\frac1n
\#\{i\in V:a_i\ne\tau y_i\}
\]
for any label vector $a\in\{-1,1\}^n$. Let $\operatorname{err}_0:=\operatorname{err}(s,y)$ denote the error of the clean Fiedler partition relative to the ground truth.

\begin{corollary}[Ground-truth error bound]
\label{cor:ground-truth}
Suppose that $\varepsilon_\alpha<\delta_2$. Then
\[
\mathbb E_\omega[
\operatorname{err}(\widetilde s,y)
]
\le
\operatorname{err}_0
+
\alpha
+
\frac1n
\#\left\{
i\in V:
|u_2(i)|\le B_\alpha
\right\}.
\]
\end{corollary}

\begin{proof}
For every realization $\omega$, the triangle inequality for the binary partition-disagreement distance gives
\[
\operatorname{err}(\widetilde s,y)
\le
\operatorname{err}_{\mathrm{clean}}(\omega)
+
\operatorname{err}(s,y).
\]
Taking expectations and applying \Cref{cor:miscluster} yields the result.
\end{proof}

\begin{remark}[Interpretation of the gap]
\label{rem:gap-interpretation}
The relevant stability parameter is $\delta_2=\min\{\lambda_2,\lambda_3-\lambda_2\}$, not $\lambda_2$ alone. A larger value of $\delta_2$ means that the Fiedler eigenvalue is better isolated from both the constant eigenvector and the higher Laplacian modes. Such spectral isolation allows the corresponding eigendirection to tolerate a larger operator-norm perturbation.
\end{remark}

\section{Numerical experiments}
\label{sec:experiments}

We report four numerical experiments designed to illustrate the perturbation estimates established in \Cref{sec:spectral,sec:clustering}. The first three experiments use a synthetic point-cloud graph, while the fourth considers Zachary's Karate Club network \citep{Zachary1977}. All reported averages are computed over independent realizations of the random diagonal potential $V_\omega$, and for every realization we form $H_\omega$ as in \eqref{eq:random-schrodinger}. Unless otherwise specified, the sign of $\widetilde u_2$ is chosen so that $\langle\widetilde u_2,u_2\rangle\ge0$. The numerical experiments illustrate the theoretical estimates but do not constitute proofs of them: an absence of violations in a finite number of simulations does not establish a probabilistic bound. All computations were implemented in Python using \texttt{NumPy}, \texttt{SciPy}, \texttt{scikit-learn}, \texttt{NetworkX}, and \texttt{Matplotlib}, with a fixed random seed for reproducibility; the eigenvalue problems were solved with the symmetric dense eigensolver \texttt{numpy.linalg.eigh}.

\subsection{Synthetic-data construction}
\label{subsec:synthetic}

\begin{figure}[ht]
\centering
\includegraphics[width=0.55\linewidth]{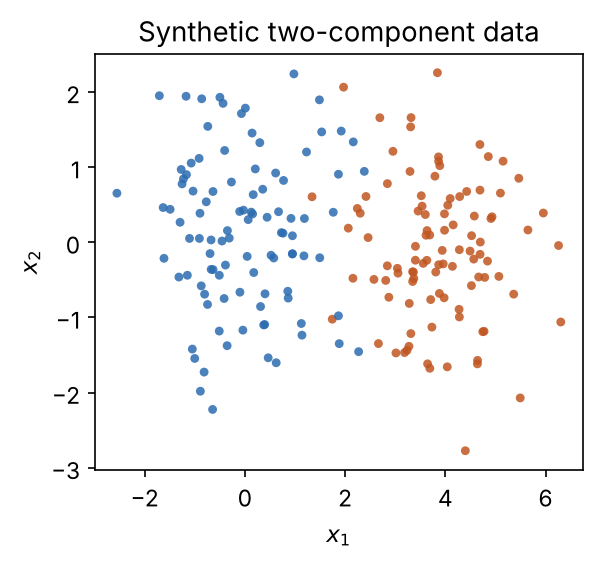}
\caption{The balanced two-component Gaussian-mixture dataset used to construct the synthetic $k$-nearest-neighbor graph ($n=200$, $k=25$, $h=1.5$).}
\label{fig:dataset}
\end{figure}

We generate $n=200$ observations from a balanced two-component Gaussian mixture in $\mathbb R^2$ (\Cref{fig:dataset}). Each component has isotropic standard deviation $1$, and the component means are separated by Euclidean distance $4$. We construct a symmetrized $k$-nearest-neighbor graph using $k=25$ and Gaussian kernel weights
\[
w_{ij}
=
\exp\left(
-\frac{\|x_i-x_j\|_2^2}{2h^2}
\right),
\qquad
h=1.5,
\]
whenever $j\in\mathcal N_k(i)$ or $i\in\mathcal N_k(j)$ (union rule). The clean combinatorial graph Laplacian is $L=D-W$. This configuration was chosen, among a small grid of $(k,h)$ values, so that the resulting spectral gap $\delta_2$ is large enough for the perturbative regime of \Cref{prop:fiedler} to be non-vacuous at moderate disorder strengths; in general, well-separated communities tend to produce a small $\lambda_2$, and hence a small $\delta_2$, which is consistent with the conservative nature of the Davis--Kahan bound discussed in \Cref{sec:discussion}. For this graph,
\[
\lambda_2=0.6463,\qquad
\lambda_3-\lambda_2=3.7818,\qquad
\delta_2=0.6463,\qquad
m_2=0.00257.
\]
For reproducibility, the random seed, the generated point cloud, and the graph parameters were held fixed while the diagonal potential $V_\omega$ was resampled independently for every trial. This separates randomness in the graph construction from randomness in $V_\omega$.

\subsection{Experiment 1: eigenvalue perturbation}
\label{subsec:exp1}

For $\sigma\in\{0,0.1,0.3,0.5,1,2,3\}$, we generate $N_{\mathrm{trial}}=200$ independent realizations of $V_\omega$. For the $r$-th realization, define
\[
\Delta_{2,r}(\sigma)
=
\left|
\widetilde\lambda_{2,r}(\sigma)-\lambda_2
\right|,
\qquad
\Delta_{\max,r}(\sigma)
=
\max_{1\le k\le n}
\left|
\widetilde\lambda_{k,r}(\sigma)-\lambda_k
\right|.
\]
The quantity $\Delta_{2,r}$ measures the perturbation of the second ordered eigenvalue, while $\Delta_{\max,r}$ corresponds directly to the simultaneous estimate in \Cref{thm:prob}. For the confidence level $\alpha=2/n$, \Cref{thm:prob} gives the theoretical bound
\begin{equation}
\label{eq:numerical-eigenvalue-bound}
\Delta_{\max,r}(\sigma)
\le
2\sigma\sqrt{\log n}
\end{equation}
with probability at least $1-2/n$. For $n=200$, $2\sqrt{\log 200}\approx4.604$.

\Cref{tab:eigenvalue} reports the empirical mean (with sample standard deviation) of $\Delta_{2,r}$ and the empirical violation frequency
\[
\widehat p_{\mathrm{viol}}(\sigma)
=
\frac{1}{N_{\mathrm{trial}}}
\sum_{r=1}^{N_{\mathrm{trial}}}
\mathbf1
\left\{
\Delta_{\max,r}(\sigma)
>
2\sigma\sqrt{\log n}
\right\},
\]
which the theorem predicts should satisfy $\mathbb P(\Delta_{\max,r}(\sigma)>2\sigma\sqrt{\log n})\le 2/n=0.01$, though a finite simulation cannot be expected to reproduce this probability exactly.

\begin{table}[ht]
\caption{Experiment 1: empirical perturbation of the second ordered eigenvalue (mean $\pm$ sample standard deviation over $N_{\mathrm{trial}}=200$ realizations), the simultaneous high-probability bound $2\sigma\sqrt{\log n}$ for $n=200$, and the observed violation frequency $\widehat p_{\mathrm{viol}}(\sigma)$ of that bound by $\Delta_{\max,r}$.}
\label{tab:eigenvalue}
\centering
\begin{tabular}{@{}cccc@{}}
\toprule
$\sigma$
&
Empirical mean of $\Delta_{2,r}$
&
Bound $2\sigma\sqrt{\log 200}$
&
$\widehat p_{\mathrm{viol}}(\sigma)$
\\
\midrule
0.0 & $0.0000 \pm 0.0000$ & $0.000$  & $0.000$ \\
0.1 & $0.0059 \pm 0.0044$ & $0.460$  & $0.000$ \\
0.3 & $0.0183 \pm 0.0129$ & $1.381$  & $0.000$ \\
0.5 & $0.0301 \pm 0.0212$ & $2.302$  & $0.000$ \\
1.0 & $0.0680 \pm 0.0475$ & $4.604$  & $0.000$ \\
2.0 & $0.1889 \pm 0.1363$ & $9.207$  & $0.000$ \\
3.0 & $0.3613 \pm 0.2133$ & $13.811$ & $0.000$ \\
\bottomrule
\end{tabular}
\end{table}

\begin{figure}[ht]
\centering
\includegraphics[width=0.62\linewidth]{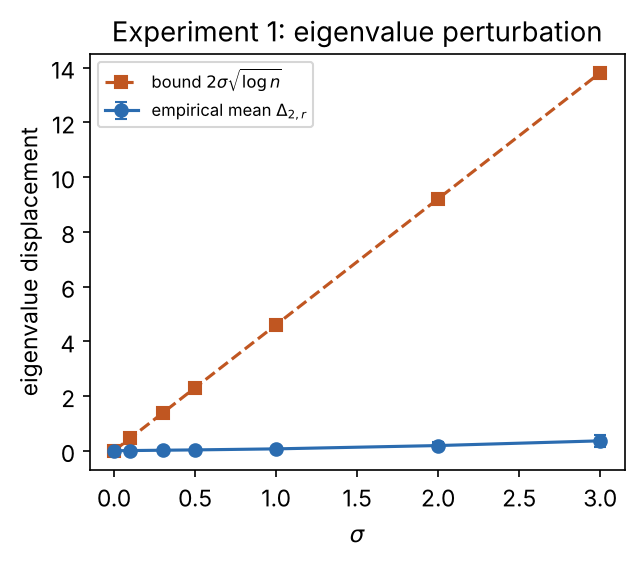}
\caption{Experiment 1: empirical mean of $\Delta_{2,r}(\sigma)$ (with $\pm1$ sample-standard-deviation error bars) against the theoretical simultaneous bound $2\sigma\sqrt{\log n}$ of \Cref{thm:prob}, for $n=200$ and $N_{\mathrm{trial}}=200$.}
\label{fig:eigenvalue}
\end{figure}

As \Cref{fig:eigenvalue} shows, the empirical mean of $\Delta_{2,r}$ lies far below the simultaneous high-probability bound $2\sigma\sqrt{\log n}$, and no violations of the bound were observed across any of the $200$ trials at any tested $\sigma$. This is expected: the bound in \eqref{eq:numerical-eigenvalue-bound} controls the \emph{maximum} eigenvalue displacement over all $n$ indices at high probability, whereas $\Delta_{2,r}$ tracks a single, typically well-behaved, eigenvalue; the gap between the two is a measure of the conservativeness of the simultaneous Weyl--Gaussian bound rather than a failure of the theory.

\subsection{Experiment 2: eigenvector and clustering stability}
\label{subsec:exp2}

\begin{figure}[ht]
\centering
\includegraphics[width=0.95\linewidth]{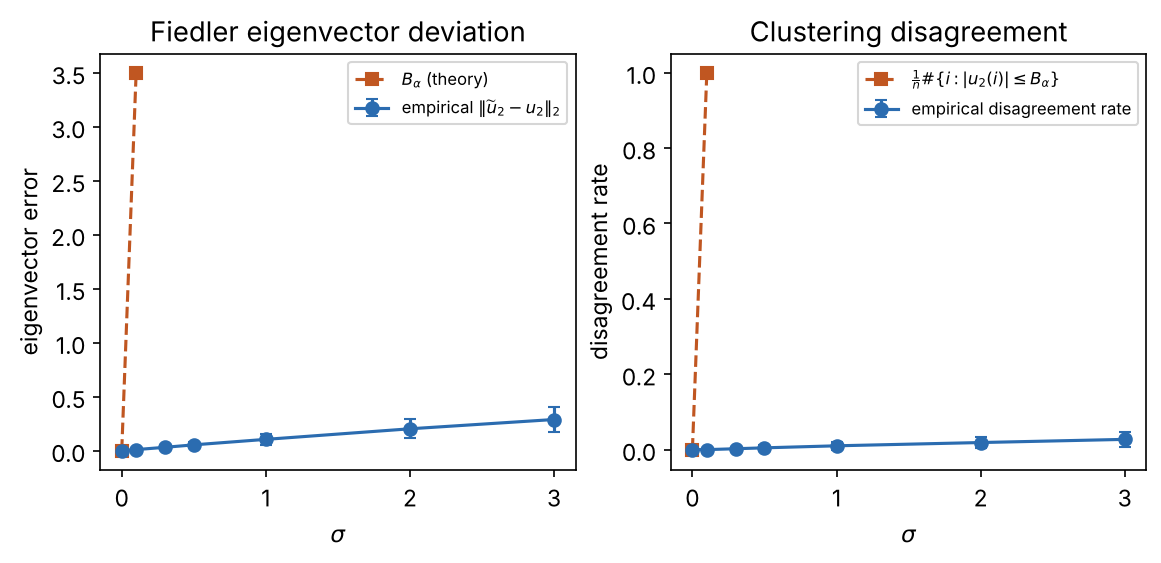}
\caption{Experiment 2. Left: empirical Fiedler eigenvector error $\|\widetilde u_2-u_2\|_2$. Right: empirical clustering disagreement rate with the clean sign partition. Theory curves (dashed) are shown only where the hypothesis $\varepsilon_\alpha<\delta_2$ of \Cref{prop:fiedler} holds.}
\label{fig:clustering}
\end{figure}

For each value of $\sigma$, we generate $N_{\mathrm{trial}}=500$ independent realizations of $H_\omega$. For each realization, we compute a normalized eigenvector $\widetilde u_{2,r}$ corresponding to the second ordered eigenvalue of $H_\omega$, align its sign by imposing $\langle\widetilde u_{2,r},u_2\rangle\ge0$, and record the eigenvector error $e_{2,r}(\sigma)=\|\widetilde u_{2,r}-u_2\|_2$ and the disagreement rate with the clean sign partition,
\[
\operatorname{err}_{\mathrm{clean},r}(\sigma)
=
\frac1n
\#\left\{
i:
\operatorname{sign}(\widetilde u_{2,r}(i))
\ne
\operatorname{sign}(u_2(i))
\right\}.
\]
For the confidence level $\alpha=2/n$, we compute $\varepsilon_\alpha$ and, whenever $\varepsilon_\alpha<\delta_2$, the theoretical bound $B_\alpha$ of \eqref{eq:Balpha}; for this graph, this regime holds only at $\sigma\in\{0,0.1\}$, where $B_\alpha(0.1)\approx3.50$. Since $m_2$ is extremely small for this $n=200$ graph ($m_2=0.00257$, corresponding to a vertex lying very close to the Fiedler threshold), the sufficient exact-recovery threshold of \Cref{rem:threshold} is
\[
\sigma_\alpha^*
=
\frac{m_2\delta_2}{(\sqrt2+m_2)\sqrt{2\log(2n/\alpha)}}
\approx
2.5\times10^{-4},
\]
which is far smaller than the disorder levels tested here. \Cref{tab:eigenvector} and \Cref{fig:clustering} therefore illustrate two complementary facts predicted by the theory: (i) the Euclidean eigenvector error $e_{2,r}(\sigma)$ grows roughly linearly in $\sigma$ and remains below the (loose, when applicable) Davis--Kahan bound $B_\alpha$; and (ii) because $m_2$ is so small, a single vertex near the partition boundary flips sides even at modest disorder, so the empirical disagreement rate is strictly positive already at $\sigma=0.3$, consistent with \Cref{rem:threshold}'s observation that a vanishingly small coordinate margin precludes any meaningful \emph{uniform} exact-recovery guarantee, even though the \emph{bulk} of the partition remains stable.

\begin{table}[ht]
\caption{Experiment 2: eigenvector deviation and clustering disagreement (mean $\pm$ sample standard deviation over $N_{\mathrm{trial}}=500$ realizations). The Davis--Kahan bound $B_\alpha$ (at $\alpha=2/n$) is reported only where $\varepsilon_\alpha<\delta_2$.}
\label{tab:eigenvector}
\centering
\begin{tabular}{@{}cccc@{}}
\toprule
$\sigma$ & $\|\widetilde u_2-u_2\|_2$ & $B_\alpha$ (theory) & $\operatorname{err}_{\mathrm{clean}}$ \\
\midrule
0.0 & $0.0000 \pm 0.0000$ & $0.000$ & $0.0000$ \\
0.1 & $0.0105 \pm 0.0057$ & $3.502$ & $0.0000$ \\
0.3 & $0.0316 \pm 0.0170$ & --      & $0.0024$ \\
0.5 & $0.0545 \pm 0.0280$ & --      & $0.0048$ \\
1.0 & $0.1053 \pm 0.0525$ & --      & $0.0102$ \\
2.0 & $0.2032 \pm 0.0891$ & --      & $0.0188$ \\
3.0 & $0.2893 \pm 0.1129$ & --      & $0.0272$ \\
\bottomrule
\end{tabular}
\end{table}

\subsection{Experiment 3: eigenvector concentration}
\label{subsec:exp3}

\begin{figure}[ht]
\centering
\includegraphics[width=0.55\linewidth]{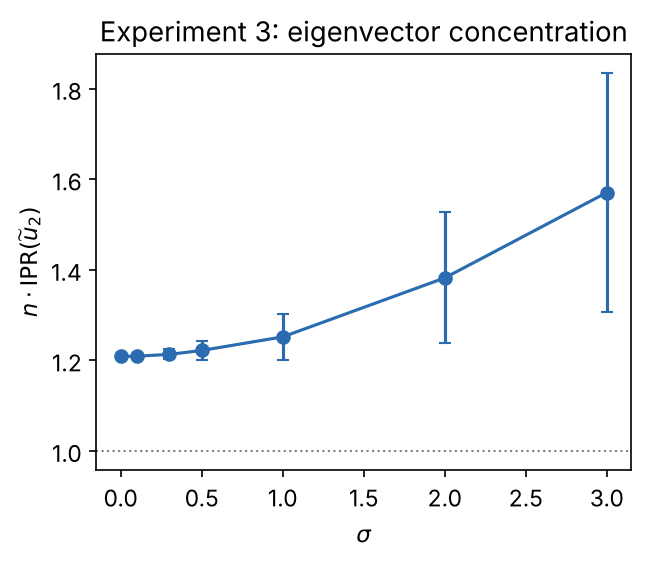}
\caption{Experiment 3: normalized inverse participation ratio $n\cdot\operatorname{IPR}(\widetilde u_2)$ as a function of $\sigma$, showing a gradual increase in eigenvector concentration with increasing disorder (dotted line: the fully delocalized reference value $1$).}
\label{fig:ipr}
\end{figure}

For a normalized vector $v\in\mathbb R^n$, define its inverse participation ratio by
\[
\operatorname{IPR}(v)
=
\sum_{i=1}^n |v(i)|^4,
\qquad
\frac1n
\le
\operatorname{IPR}(v)
\le
1,
\qquad
1\le n\operatorname{IPR}(v)\le n.
\]
The lower bound is attained by a vector with equal-magnitude coordinates, while the upper bound is attained by a vector supported on a single vertex. For each value of $\sigma$ we estimate $\mathbb E_\omega[n\operatorname{IPR}(\widetilde u_2)]$ using $N_{\mathrm{trial}}=500$ independent realizations (\Cref{tab:ipr}, \Cref{fig:ipr}). An increase in the IPR indicates increasing concentration of the eigenvector on a smaller number of vertices. However, on a finite irregular graph such an increase does not by itself establish an Anderson localization transition. We therefore interpret this experiment descriptively, as an investigation of finite-dimensional eigenvector concentration, and do not assert a universal critical value of $\sigma$ or a localization threshold of the form $\sigma_c=\sqrt{\lambda_2(L)}$.

\begin{table}[ht]
\caption{Experiment 3: mean $\pm$ sample standard deviation of the normalized inverse participation ratio $n\cdot\operatorname{IPR}(\widetilde u_2)$ over $N_{\mathrm{trial}}=500$ realizations.}
\label{tab:ipr}
\centering
\begin{tabular}{@{}cc@{}}
\toprule
$\sigma$ & $n\cdot\operatorname{IPR}(\widetilde u_2)$ \\
\midrule
0.0 & $1.208 \pm 0.000$ \\
0.1 & $1.209 \pm 0.003$ \\
0.3 & $1.213 \pm 0.011$ \\
0.5 & $1.222 \pm 0.022$ \\
1.0 & $1.252 \pm 0.051$ \\
2.0 & $1.382 \pm 0.145$ \\
3.0 & $1.571 \pm 0.265$ \\
\bottomrule
\end{tabular}
\end{table}

\subsection{Experiment 4: Zachary's Karate Club network}
\label{subsec:exp4}

We apply the same procedure to Zachary's Karate Club network \citep{Zachary1977}, which has $n=34$ vertices and the standard two-faction reference partition (``Mr.\ Hi'' versus ``Officer''). We construct the combinatorial Laplacian from the unweighted adjacency matrix and consider $H_\omega=L+\sigma V_\omega$ as before. For this graph,
\[
\lambda_2=1.1871,\qquad
\lambda_3-\lambda_2=1.2072,\qquad
\delta_2=1.1871,\qquad
m_2=0.01368.
\]
For each value of $\sigma\in\{0,0.1,0.3,0.5,1,2,3\}$ we generate $N_{\mathrm{trial}}=500$ independent realizations of $V_\omega$ and report, in \Cref{tab:karate}: (i) the mean and standard deviation of $|\widetilde\lambda_2-\lambda_2|$; (ii) the mean eigenvector error $\|\widetilde u_2-u_2\|_2$ after sign alignment; (iii) the disagreement rate with the clean Fiedler partition; (iv) the error relative to the reference community labels, $\operatorname{err}(\widetilde s, y)$; and (v) the normalized inverse participation ratio $n\operatorname{IPR}(\widetilde u_2)$. The clean Fiedler bipartition itself achieves $\operatorname{err}_0=\operatorname{err}(s,y)\approx0.029$ (one misclassified vertex out of $34$) relative to the reference labels, consistent with the well-known near-perfect recovery of the Karate Club communities by the unweighted Fiedler vector. No claim of a localization transition is made from this experiment; changes in the IPR are interpreted only as evidence of increasing or decreasing eigenvector concentration on this finite graph.

\begin{table}[ht]
\caption{Experiment 4 (Karate Club, $n=34$): mean $\pm$ sample standard deviation over $N_{\mathrm{trial}}=500$ realizations. $\operatorname{err}_{\mathrm{clean}}$ is disagreement with the clean Fiedler partition; $\operatorname{err}(\widetilde s,y)$ is error relative to the reference community labels.}
\label{tab:karate}
\centering
\small
\begin{tabular}{@{}cccccc@{}}
\toprule
$\sigma$ & $|\widetilde\lambda_2-\lambda_2|$ & $\|\widetilde u_2-u_2\|_2$ & $\operatorname{err}_{\mathrm{clean}}$ & $\operatorname{err}(\widetilde s,y)$ & $n\operatorname{IPR}(\widetilde u_2)$ \\
\midrule
0.0 & $0.000\pm0.000$ & $0.000\pm0.000$ & $0.000$ & $0.029$ & $2.064\pm0.000$ \\
0.1 & $0.019\pm0.015$ & $0.034\pm0.010$ & $0.000$ & $0.029$ & $2.059\pm0.081$ \\
0.3 & $0.060\pm0.044$ & $0.103\pm0.031$ & $0.004$ & $0.034$ & $2.095\pm0.216$ \\
0.5 & $0.098\pm0.082$ & $0.179\pm0.069$ & $0.009$ & $0.039$ & $2.185\pm0.387$ \\
1.0 & $0.306\pm0.219$ & $0.432\pm0.224$ & $0.055$ & $0.079$ & $3.750\pm2.574$ \\
2.0 & $1.009\pm0.630$ & $0.870\pm0.304$ & $0.236$ & $0.240$ & $7.055\pm5.056$ \\
3.0 & $1.831\pm0.896$ & $1.030\pm0.248$ & $0.336$ & $0.330$ & $9.503\pm6.671$ \\
\bottomrule
\end{tabular}
\end{table}

\begin{figure}[ht]
\centering
\includegraphics[width=0.95\linewidth]{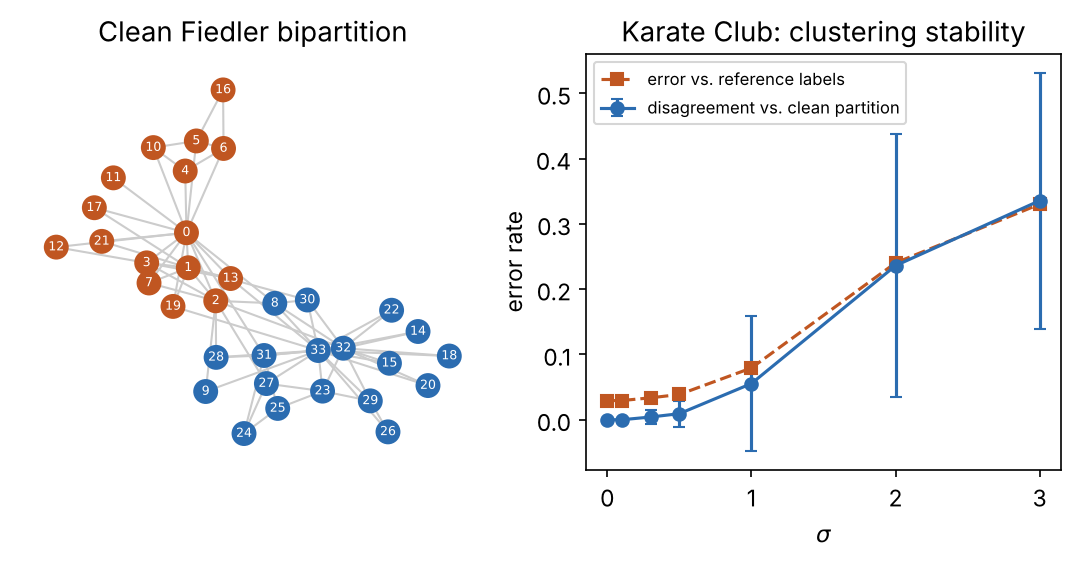}
\caption{Experiment 4. Left: the clean Fiedler bipartition of the Karate Club network (vertex colors indicate the two sides of the clean sign partition). Right: disagreement rate with the clean partition and error rate relative to the reference community labels, as functions of $\sigma$, over $N_{\mathrm{trial}}=500$ realizations.}
\label{fig:karate}
\end{figure}

\section{Discussion}
\label{sec:discussion}

The deterministic estimate
\[
\max_{1\le k\le n}
|\widetilde\lambda_k-\lambda_k|
\le
\sigma\|V_\omega\|_{\mathrm{op}}
\]
shows that the spectral displacement is controlled by the largest absolute site variable. Under independent standard Gaussian disorder, this yields, for every $\alpha\in(0,1)$,
\[
\max_{1\le k\le n}
|\widetilde\lambda_k-\lambda_k|
\le
\sigma
\sqrt{
2\log\!\left(\frac{2n}{\alpha}\right)
}
\]
with probability at least $1-\alpha$. In particular, choosing $\alpha=2/n$ gives the bound
\[
\max_{1\le k\le n}
|\widetilde\lambda_k-\lambda_k|
\le
2\sigma\sqrt{\log n}
\]
with probability at least $1-2/n$. The order $\sigma\sqrt{\log n}$ is consistent with the asymptotic order of the maximum of $n$ independent Gaussian variables (\Cref{rem:gaussian-order}), although the numerical constant in the finite-sample estimate is not claimed to be optimal; this is reflected numerically in \Cref{subsec:exp1}, where the empirical mean displacement lies well below the simultaneous bound.

Stability of the eigendirection associated with the clean Fiedler vector is governed by the spectral separation $\delta_2=\min\{\lambda_2,\lambda_3-\lambda_2\}$, rather than by $\lambda_2$ alone. The term $\lambda_2$ measures the separation from the constant eigenvector, while $\lambda_3-\lambda_2$ measures the separation from the next higher Laplacian mode. If either separation is small, a small perturbation may produce a substantial rotation of the eigendirection. This trade-off is visible in our own synthetic experiment (\Cref{subsec:synthetic}): a strongly bimodal point cloud with a weak inter-cluster bridge produces a small $\lambda_2$ and hence a small $\delta_2$, which in turn forces the Davis--Kahan bound to be vacuous except at very small $\sigma$. We selected graph parameters with moderately overlapping clusters specifically so that $\delta_2$ would be large enough to exhibit the theorem's regime at an observable disorder level; this reflects an intrinsic trade-off between well-separated communities (small $\lambda_2$, fragile spectral gap) and a large spectral gap (robust eigendirection, less sharply separated communities).

The perturbation estimate controls the global Euclidean error $\|\widetilde u_2-u_2\|_2$ after the sign of $\widetilde u_2$ has been aligned with that of $u_2$. Preservation of individual cluster assignments depends additionally on the coordinates of the clean Fiedler vector. In particular, vertices for which $|u_2(i)|$ is small lie near the zero-threshold boundary and may change sides under a small perturbation. The minimum coordinate margin $m_2=\min_{1\le i\le n}|u_2(i)|$ therefore enters the sufficient condition for exact preservation of the clean sign partition. If $m_2=0$, no positive perturbation threshold derived from a uniform sign-margin argument can guarantee preservation of every vertex; our synthetic graph, with $m_2\approx0.0026$, illustrates this fragility numerically, since the resulting threshold $\sigma_\alpha^*\approx2.5\times10^{-4}$ (\Cref{subsec:exp2}) is far smaller than any disorder level at which the bulk of the partition is empirically observed to remain stable. This gap between a worst-case, uniform guarantee and the empirically robust \emph{majority} of vertex assignments is expected: \Cref{thm:cluster} and \Cref{cor:exact-clean} are nodewise and uniform results, and a single fragile boundary vertex does not reflect the stability of the partition as a whole.

The quantity
\[
\sigma_\alpha^*
=
\frac{
m_2\delta_2
}{
(\sqrt{2}+m_2)
\sqrt{
2\log\!\left(\dfrac{2n}{\alpha}\right)
}
}
\]
is a sufficient disorder threshold obtained from the combination of the operator-norm concentration estimate, the eigenvector perturbation bound, and the coordinate-margin condition. When $\sigma<\sigma_\alpha^*$, the clean and perturbed sign partitions agree with probability at least $1-\alpha$. This threshold is not claimed to be necessary or sharp; in particular, clustering may remain stable when $\sigma$ exceeds $\sigma_\alpha^*$, as our Karate Club experiment illustrates (\Cref{subsec:exp4}): the empirical disagreement rate remains exactly zero at $\sigma=0.1$ and below one percent at $\sigma=0.3$, even though $m_2$ is again small. Conversely, the theorem controls agreement with the clean Fiedler partition, not necessarily agreement with an external ground-truth partition; ground-truth accuracy also depends on the baseline error $\operatorname{err}_0$ of the clean spectral partition, which for the Karate Club network is already as low as $0.029$. The clustering estimate is conservative because it uses $\|\widetilde u_2-u_2\|_\infty\le\|\widetilde u_2-u_2\|_2$; sharper nodewise stability results would require entrywise eigenvector perturbation estimates that exploit additional structure of the graph and its eigenvectors.

The operator $H_\omega$ models independent random on-site penalties, or node-level heterogeneity. It does not directly model noisy point locations, missing edges, or random edge weights. Such forms of data corruption would generally alter both the weight matrix and the degree matrix, producing a nondiagonal perturbation of the graph Laplacian. Moreover, $H_\omega$ is generally not itself a graph Laplacian:
\[
H_\omega\mathbf1
=
\sigma V_\omega\mathbf1
\ne0
\]
almost surely under the Gaussian model when $\sigma>0$, and $H_\omega$ need not be positive semidefinite. Consequently, its second ordered eigenvector does not automatically retain the variational, connectivity, or graph-cut interpretation of a Fiedler vector. Its use as an approximate embedding coordinate is justified here only in the perturbative regime where it remains close to the clean Fiedler vector of $L$.

The inverse participation ratio provides a useful descriptive statistic for the concentration of a normalized eigenvector. On a fixed finite graph, an increase in the IPR does not by itself establish Anderson localization or a localization transition; the numerical IPR experiments in this work (\Cref{subsec:exp3,subsec:exp4}) are therefore interpreted as an exploratory study of finite-dimensional eigenvector concentration, and no universal critical disorder value is asserted.

\subsection{Limitations and extensions}

Several directions remain open. First, although the Gaussian eigenvalue estimates extend to site variables satisfying a uniform sub-Gaussian tail bound, correlated and heavy-tailed potentials require different probabilistic controls; truncation, robust concentration methods \citep{Tropp2015}, or assumptions on dependence may be needed in those settings. Second, a more direct model of uncertainty in data analysis would perturb the observed points or graph weights and study the resulting random Laplacian $\widetilde L=\widetilde D-\widetilde W$, which preserves the Laplacian structure but is generally nondiagonal and dependent across matrix entries. Third, the present clustering analysis concerns a simple Fiedler eigenvalue and a two-way sign partition; extension to $q$ clusters requires perturbation bounds for the invariant subspaces spanned by several eigenvectors, together with a careful analysis of the subsequent $q$-means step \citep{Rohe2011}. Fourth, it would be useful to develop entrywise eigenvector estimates that improve on the general inequality $\|\cdot\|_\infty\le\|\cdot\|_2$, potentially yielding sharper bounds on the number of vertices whose assignments change. Finally, extensions to the normalized Laplacian $\mathcal L=I-D^{-1/2}WD^{-1/2}=D^{-1/2}LD^{-1/2}$ and the random-walk Laplacian $L_{\mathrm{rw}}=I-D^{-1}W$ would be of practical interest \citep{vonLuxburg2007}; care is needed because perturbing the data or edge weights also perturbs the degree normalization.

\section{Conclusion}
\label{sec:conclusion}

We studied the finite random Schr\"odinger operator $H_\omega=L+\sigma V_\omega$, obtained by adding an independent random diagonal potential to the combinatorial Laplacian of a weighted data graph. The model represents random node-level heterogeneity and provides a finite-dimensional setting in which the spectrum of the perturbed operator can be compared with that of the original graph Laplacian. Our first result is the deterministic estimate
\[
\max_{1\le k\le n}
|\widetilde\lambda_k-\lambda_k|
\le
\sigma\|V_\omega\|_{\mathrm{op}}.
\]
For independent standard Gaussian site variables, this gives, with probability at least $1-\alpha$,
\[
\max_{1\le k\le n}
|\widetilde\lambda_k-\lambda_k|
\le
\sigma
\sqrt{
2\log\!\left(\frac{2n}{\alpha}\right)
}.
\]
The same argument extends, with the appropriate tail constant, to site variables satisfying a uniform sub-Gaussian tail bound.

We also obtained a perturbation estimate for the eigendirection associated with a simple Fiedler eigenvalue of the clean graph Laplacian. The relevant stability parameter is $\delta_2=\min\{\lambda_2,\lambda_3-\lambda_2\}$. When the random perturbation is small relative to this separation, the second ordered eigenvector of $H_\omega$, after sign alignment, remains close to the clean Fiedler vector. Combining this eigenvector estimate with the coordinate margins of the clean Fiedler vector gives a high-probability bound on disagreement between the clean and perturbed sign partitions. The resulting condition is sufficient rather than necessary and depends on both the spectral separation $\delta_2$ and the distribution of the coordinates $|u_2(i)|$.

The numerical experiments on a synthetic graph and on Zachary's Karate Club network illustrate the eigenvalue perturbation, eigenvector deviation, partition disagreement, and finite-dimensional eigenvector concentration produced by the random diagonal potential, and are consistent with the qualitative predictions of the theory, including its conservativeness and its sensitivity to the coordinate margin $m_2$. They should not be interpreted as establishing a universal Anderson localization transition.

Overall, the analysis clarifies the regime in which eigenvectors of the random Schr\"odinger operator may serve as approximations to the corresponding eigenvectors of the clean graph Laplacian. Extending the framework to random edge perturbations, noisy point-cloud observations, multidimensional spectral embeddings, and sharper entrywise eigenvector estimates provides a natural direction for future work.

\section*{Data availability}
The synthetic data, the Karate Club network \citep{Zachary1977} (accessed via \texttt{NetworkX}), and the Python code used are available upon reasonable request.

\section*{Usage of Large Language Models}
We used large language models (LLMs) as a writing and proofreading aid: for wording and copy-editing individual sections of the text, for formatting assistance with the \LaTeX\ source, and for drafting boilerplate portions of the numerical-experiment and plotting code described in \Cref{sec:experiments}. All mathematical statements, proofs, experimental design choices, and numerical results in this manuscript were produced, verified, and are taken full responsibility for by the authors. No LLM was used to generate research ideas, theorems, or proofs, and all LLM-assisted text and code were reviewed and edited by the authors prior to inclusion.

\bibliography{bibliography_iclr}
\bibliographystyle{iclr2026_conference}

\end{document}